\documentclass[12pt,a4paper]{article}
\usepackage[T1]{fontenc}
\usepackage[utf8]{inputenc}
\usepackage{lmodern}
\usepackage{amsmath,amssymb,amsthm,mathtools}
\usepackage[margin=28mm]{geometry}
\usepackage{microtype}
\usepackage{enumitem}
\usepackage{booktabs}
\usepackage{xcolor}
\usepackage[colorlinks=true,linkcolor=black,citecolor=black,urlcolor=black]{hyperref}
\hypersetup{pdftitle={Conditional logarithmic stability for an inverse heat source problem from two local measurements},pdfsubject={Uniqueness and conditional stability for an inverse heat source problem}}
\numberwithin{equation}{section}
\newtheorem{theorem}{Theorem}[section]
\newtheorem{lemma}[theorem]{Lemma}
\newtheorem{proposition}[theorem]{Proposition}

\theoremstyle{remark}
\newtheorem{remark}[theorem]{Remark}

\makeatletter
\renewenvironment{proof}[1][\proofname]{%
  \par\pushQED{\qed}\normalfont\topsep6\p@\@plus6\p@\relax
  \trivlist\item[\hskip\labelsep\color{black}\bfseries #1\@addpunct{.}]\ignorespaces
}{%
  \popQED\endtrivlist\@endpefalse
}
\makeatother

\newcommand{\Om}{\Omega}
\newcommand{\om}{\Omega_0}
\newcommand{\HH}{L^2(\Om)}
\newcommand{\HHloc}{L^2(\om)}
\newcommand{\CT}{C([0,T];L^2(\Om))}
\newcommand{\norm}[1]{\left\|#1\right\|}
\newcommand{\abs}[1]{\left|#1\right|}

\newcommand{\dd}{\,\mathrm d}
\newcommand{\Id}{I}

\setlist[enumerate]{itemsep=3pt,topsep=5pt}
\allowdisplaybreaks[1]
\title{Conditional logarithmic stability for an inverse\protect\\heat source problem from two local measurements}
\author{Ziying Yang \quad and\quad  Ganghua Yuan\\
KLAS, School of Mathematics and Statistics, Northeast Normal University,\\
Changchun, Jilin 130024, China\\
Emails: ziyingyang111@nenu.edu.cn; yuangh925@nenu.edu.cn}
\date{}

\begin{document}
\maketitle
\vspace{-1.7em}

\begin{abstract}
\textcolor{black}{In this paper, we are concerned with recovering the spatial source in the heat equation from local temperature measurements. We show that a single local measurement does not determine the source uniquely when the unobserved part of the domain contains a nonempty open set, even under a Dirichlet Laplacian a priori bound on the source difference. We therefore consider two local temperature measurements at distinct positive times. Uniqueness of the source in $L^2(\Omega)$ is established without any additional regularity assumption. Under an a priori bound on the Dirichlet Laplacian of the source difference, we obtain a conditional logarithmic stability estimate for the source difference and a conditional stability estimate with a squared logarithmic denominator for the solution difference. The proofs rely on a weighted two-time identity for the heat semigroup and the Lebeau--Robbiano spectral inequality.}
\end{abstract}



\section{Introduction and main results}\label{sec:intro}

In this paper, we consider an inverse source problem for the following initial-boundary value problem:
\begin{equation}\label{eq:model}
\begin{cases}
\partial_tu-a\Delta u=e^{-\gamma t}f(x),
& (x,t)\in Q_T:=\Omega\times(0,T),\\
u=0,
& (x,t)\in\Sigma_T:=\partial\Omega\times(0,T),\\
u(\cdot,0)=u_0,
& x\in\Omega,
\end{cases}
\end{equation}
where $\Omega\subset\mathbb R^d$, $d\geq1$, is a bounded connected domain with $C^2$ boundary, $a>0$ and $\gamma>0$ are fixed, $T>0$, and $u_0\in L^2(\Omega)$ is given. 
When $f\in L^2(\Omega)$, the equation \eqref{eq:model} admits a unique mild solution $u[f]\in C([0,T];L^2(\Omega))$. We consider the following inverse source problem.

{\bf (IP).} Recover the source $f\in L^2(\Omega)$ by the observation data
\[
u[f](\cdot,T_1)|_{\Omega_0},\qquad
u[f](\cdot,T_2)|_{\Omega_0},
\]
where $\Omega_0\subset\Omega$ is an arbitrarily fixed nonempty open set and $0<T_1<T_2\leq T$. 

{\color{black}
The identification of unknown heat sources is important in many applications, such as locating pollution sources \cite{ElBadiaHaDuong2002}, determining heat loss distributions in electrical machines \cite{Hannukainen2021}, and reconstructing internal heat sources in biological tissues \cite{Ye2024}. In these problems, the source is spatially distributed, while measurements are usually available only on part of the domain. This motivates inverse source problems for heat equations with incomplete observations.

Inverse source problems for parabolic equations have been studied by many methods, including Carleman estimates; see \cite{Huang2020,Yamamoto2009} and the references therein. The available stability results depend on the observation set, the measured data, and the a priori assumptions on the source. For a one-dimensional degenerate parabolic equation, Cannarsa, Tort, and Yamamoto \cite[Theorems 3.1 and 5.1]{CannarsaTortYamamoto2010} proved Lipschitz stability by Carleman estimates, using global spatial data involving second derivatives and additional boundary or interior data. For the heat equation in the whole space with a time-dependent diffusion coefficient, Duc et al. \cite{DucMinhThanh2021} obtained conditional Hölder stability from a full-domain final-time observation under a Sobolev bound on the source.

Closely related is Cheng and Liu \cite{ChengLiu2020}, who studied the inverse source problem for the one-dimensional heat equation on an interval with local measurements at fixed times. They gave an example showing that one local measurement is not enough to determine the source, and proved uniqueness from two local measurements under a non-resonance condition, together with spectral-cutoff-dependent stability estimates. In the present work, the one-measurement nonuniqueness result is extended to general bounded connected $C^2$ domains, even under a Dirichlet Laplacian bound on the source difference, provided that the unobserved part of the domain contains a nonempty open set. For two local measurements, an integral identity valid at resonance is used to prove uniqueness without a non-resonance condition.

Zhang and Li \cite{ZhangLi2026} proposed a physics-informed neural-network method for the inverse source problem with local measurements at two distinct times. Their error analysis relies on a one-dimensional finite sine-space estimate and, in higher dimensions, on an adjoint-defined source norm controlled by local $L^1$ data. In contrast, the present work gives conditional logarithmic stability in the standard global $L^2(\Omega)$-norm on the fixed infinite-dimensional class $\mathcal F_{M_0}$. Although spectral cutoffs are used in the proof, the final stability estimate does not depend on a prescribed cutoff or require a separate spectral-tail tolerance. Adjoint-defined source norms also appear in \cite{ChengLiZhangZhang2025} for the complex Ginzburg--Landau equation.

Other conditional logarithmic stability results use different observation settings. For thin observation sets, Yu, Li, and Zhang \cite{YuLiZhang2026} proved conditional logarithmic stability under a spectral Sobolev prior and a quantitative noncancellation condition on the terminal spectral multipliers. Their result uses terminal supremum-norm observations and assumes that the prescribed temporal forcing vanishes on a nontrivial interval immediately preceding the observation time. Li, Li, and Zhou \cite{LiLiZhou2026} considered full-time interior observations under a Sobolev prior and terminal observations under a spectral Gevrey prior. In the present work, the data are two local $L^2$ profiles at fixed positive times, and the source difference is not assumed to vanish before the observation times.

Let $A=-\Delta$ be the Dirichlet Laplacian with
\begin{equation}\label{eq:operator}
D(A)=H^2(\Omega)\cap H_0^1(\Omega).
\end{equation}

For the stability estimate, we introduce
\begin{equation}\label{eq:sourceclass}
\mathcal F_{M_0}:=\left\{f\in D(A):\|Af\|_{L^2(\Omega)}\leq M_0\right\},\qquad M_0>0.
\end{equation}
If $f_1,f_2\in\mathcal F_{M_0}$, then
\begin{equation}\label{eq:differenceprior}
\|A(f_1-f_2)\|_{L^2(\Omega)}\leq 2M_0.
\end{equation}

\begin{theorem}[Uniqueness]\label{thm:uniqueness}
For $f_1,f_2\in L^2(\Omega)$, if
\begin{equation}\label{eq:equaldata}
u[f_1](\cdot,T_j)|_{\Omega_0}
=
u[f_2](\cdot,T_j)|_{\Omega_0}
\quad\text{in }L^2(\Omega_0),\qquad j=1,2,
\end{equation}
then $f_1=f_2$ in $L^2(\Omega)$, and $u[f_1]=u[f_2]$ in $C([0,T];L^2(\Omega))$.
\end{theorem}

\begin{theorem}[Conditional logarithmic stability]\label{thm:stability}
Let $f_1,f_2\in\mathcal F_{M_0}$ and set $M=2M_0$. There is $C>0$, depending only on $\Omega$, $\Omega_0$, $a$, $\gamma$, $T_1$, $T_2$, such that
\begin{equation}\label{eq:mainbound}
\|f_1-f_2\|_{L^2(\Omega)}
\leq\frac{CM}{\displaystyle\ln\left(
\frac{M}{\sum\limits_{j=1}^{2}\|u[f_1]-u[f_2](\cdot,T_j)\|_{L^2(\Omega_0)}}
\right)},
\end{equation}
and
\begin{equation}\label{eq:mainstate}
\|u[f_1]-u[f_2]\|_{C([0,T];L^2(\Omega))}
\leq\frac{CM}{\left[\displaystyle\ln\left(
\frac{M}{\sum\limits_{j=1}^{2}\|u[f_1]-u[f_2](\cdot,T_j)\|_{L^2(\Omega_0)}}
\right)\right]^2}.
\end{equation}
The constant $C$ is independent of $M$, $f_1$, $f_2$, $u_0$, and $T\geq T_2$.
\end{theorem}

For the stability estimate, an a priori bound is needed. Without such a bound, the inverse problem is unstable. Hou \cite{Hou2024} studied the inverse source problem for the radially symmetric heat equation in a ball: with two local measurements, the problem is unstable without a priori information, while an $H^p$-type bound gives conditional Hölder stability. That estimate relies on analytic continuation to the whole domain and on a stability assumption for this continuation. In the present work, the $D(A)$ bound on $f_1-f_2$ controls the high-frequency part, and together with the local spectral inequality and two spectral cutoffs, it gives conditional logarithmic stability in the global $L^2(\Omega)$-norm without analytic continuation. The proof is based on a two-time identity for the heat semigroup and the Lebeau--Robbiano spectral inequality \cite{LebeauRobbiano1995,Apraiz2014}.

The paper is organized as follows. Section \ref{sec:prelim} gives the multiplier and observation estimates. Section \ref{sec:singlelocal} gives the nonuniqueness example for one local measurement and discusses conditions that restore uniqueness. Section \ref{sec:local} proves Theorems \ref{thm:uniqueness} and \ref{thm:stability}. Section \ref{sec:conclusion} contains concluding remarks.
}

\section{\textcolor{black}{Preliminaries}}\label{sec:prelim}

\textcolor{black}{We recall the spectral representation of the direct problem and the estimates used in the subsequent analysis.}

\subsection{\textcolor{black}{Spectral representation and multiplier estimates}}

We use the Dirichlet Laplacian $A=-\Delta$ introduced in \eqref{eq:operator}. The operator $A$ is positive and self-adjoint in $L^2(\Omega)$ and has compact resolvent. Hence, there exist an orthonormal basis $\{\varphi_n\}_{n=1}^\infty$ of $L^2(\Omega)$ and a sequence of positive eigenvalues
\[
0<\lambda_1\leq\lambda_2\leq\cdots,
\qquad \lambda_n\longrightarrow+\infty,
\]
such that
\[
A\varphi_n=\lambda_n\varphi_n
\quad\text{in }\Omega,
\qquad
\varphi_n=0
\quad\text{on }\partial\Omega.
\]
For $v\in L^2(\Omega)$, write $v_n=(v,\varphi_n)_{L^2(\Omega)}$. The domain $D(A)$ is characterized spectrally by
\[
D(A)=\left\{v\in L^2(\Omega):
\sum_{n=1}^{\infty}\lambda_n^2|v_n|^2<\infty\right\},
\qquad
\|Av\|_{L^2(\Omega)}^2
=\sum_{n=1}^{\infty}\lambda_n^2|v_n|^2.
\]

The operator $-aA$ generates an analytic semigroup of contractions
$\{S(t)\}_{t\geq0}$ on $L^2(\Omega)$; see, e.g.,
\cite{Pazy1983}. Its spectral representation is
\begin{equation}\label{eq:semigroup}
S(t)v=e^{-atA}v
=\sum_{n=1}^{\infty}e^{-a\lambda_nt}v_n\varphi_n,
\qquad t\geq0.
\end{equation}
In particular,
\begin{equation}\label{eq:semigroup-decay}
\|S(t)v\|_{L^2(\Omega)}
\leq e^{-a\lambda_1t}\|v\|_{L^2(\Omega)},
\qquad t\geq0.
\end{equation}

For $f\in L^2(\Omega)$, let $u[f]$ denote the mild solution of problem
\eqref{eq:model}. It is given by
\begin{equation}\label{eq:mild}
u[f](t)
=S(t)u_0+\int_0^t S(t-s)e^{-\gamma s}f\,\mathrm ds,
\qquad 0\leq t\leq T.
\end{equation}
In particular, $u[f]\in C([0,T];L^2(\Omega))$.

For $t\geq0$ and $\lambda>0$, define
\begin{equation}\label{eq:qdefinition}
q_t(\lambda)=\int_0^t e^{-(a\lambda-\gamma)s}\,\mathrm ds
=\begin{cases}
\dfrac{1-e^{-(a\lambda-\gamma)t}}{a\lambda-\gamma},
& a\lambda\neq\gamma,\\[1.2ex]
t,&a\lambda=\gamma.
\end{cases}
\end{equation}
Taking the Fourier coefficients of the Bochner integral in \eqref{eq:mild}, we obtain
\begin{equation}\label{eq:spectralrepresentation}
u[f](t)
=S(t)u_0+e^{-\gamma t}
\sum_{n=1}^{\infty}q_t(\lambda_n)f_n\varphi_n,
\qquad 0\leq t\leq T,
\end{equation}
where $f_n=(f,\varphi_n)_{L^2(\Omega)}$. The series converges in $L^2(\Omega)$.

For $f_1,f_2\in L^2(\Omega)$, set
\begin{equation}\label{eq:differences}
w:=u[f_1]-u[f_2].
\end{equation}
Then $w$ solves
\begin{equation}\label{eq:differenceproblem}
\begin{cases}
\partial_t w-a\Delta w=e^{-\gamma t}(f_1-f_2),
& (x,t)\in Q_T,\\
w=0,
& (x,t)\in\Sigma_T,\\
w(\cdot,0)=0,
& x\in\Omega.
\end{cases}
\end{equation}

\textcolor{black}{Subtracting the mild solution representations for $u[f_1]$ and $u[f_2]$, and changing variables $r=t-s$, we obtain
\begin{equation}\label{eq:wQ}
\begin{aligned}
w(t)&=e^{-\gamma t}\int_0^t e^{\gamma r}S(r)\textcolor{black}{(f_1-f_2)}\,\mathrm dr,\\
w_n(t)&=e^{-\gamma t}q_t(\lambda_n)\textcolor{black}{(f_1-f_2,\varphi_n)_{L^2(\Omega)}},
\qquad t>0.
\end{aligned}
\end{equation}
Here the first identity holds in $L^2(\Omega)$, and the second follows by taking the $L^2(\Omega)$-inner product with $\varphi_n$ and using the definition of $q_t(\lambda_n)$.}

We next record a continuous-dependence estimate for the solution with respect to the source.
\begin{lemma}[Continuous dependence on the source]\label{lem:state}
Let $f_1,f_2\in L^2(\Omega)$, and define
\[
w(t)=u[f_1](t)-u[f_2](t).
\]
Then
\begin{equation}\label{eq:stateestimate}
\|w\|_{C([0,T];L^2(\Omega))}
\leq K_T\|\textcolor{black}{f_1-f_2}\|_{L^2(\Omega)},
\qquad
K_T=\min\left\{T,\frac{1}{a\lambda_1}\right\}.
\end{equation}
\end{lemma}
\begin{proof}
Since the initial datum is the same for both solutions, \eqref{eq:mild} gives
\[
w(t)=\int_0^t S(t-s)e^{-\gamma s}\textcolor{black}{(f_1-f_2)}\,\mathrm ds.
\]
Using \eqref{eq:semigroup-decay} and $e^{-\gamma s}\leq1$, we obtain
\[
\begin{aligned}
\|w(t)\|_{L^2(\Omega)}
&\leq\int_0^t e^{-a\lambda_1(t-s)}e^{-\gamma s}
\|\textcolor{black}{f_1-f_2}\|_{L^2(\Omega)}\,\mathrm ds\\
&\leq\min\left\{t,\frac{1}{a\lambda_1}\right\}
\|\textcolor{black}{f_1-f_2}\|_{L^2(\Omega)}.
\end{aligned}
\]
Taking the supremum over $t\in[0,T]$ proves \eqref{eq:stateestimate}.
\end{proof}

We shall use the following bounds for the scalar multiplier \(q_s(\lambda)\).

\begin{lemma}[Two-sided multiplier bound]\label{lem:multiplier}
For each $s>0$,
\begin{equation}\label{eq:qbounds}
\frac{c_s}{\lambda}\leq q_s(\lambda)\leq\frac{C_s}{\lambda},
\qquad \lambda\geq\lambda_1,
\qquad
c_s=\frac{1-e^{-a\lambda_1s}}{a}>0,
\quad C_s=\frac{e^{\gamma s}}{a}.
\end{equation}
In particular, $q_s(\lambda)>0$, including when $a\lambda=\gamma$.
\end{lemma}
\begin{proof}
For $0\leq r\leq s$, we have $1\leq e^{\gamma r}\leq e^{\gamma s}$. Hence
\begin{equation}\label{eq:qproof}
\frac{1-e^{-a\lambda s}}{a\lambda}
\leq\int_0^s e^{-a\lambda r}e^{\gamma r}\,\mathrm dr
\leq e^{\gamma s}\frac{1-e^{-a\lambda s}}{a\lambda}.
\end{equation}
Since $\lambda\geq\lambda_1$, the inequality
$1-e^{-a\lambda s}\geq1-e^{-a\lambda_1s}$ yields the lower bound, while
$1-e^{-a\lambda s}\leq1$ yields the upper bound.
\end{proof}
\textcolor{black}{For $v\in L^2(\Omega)$, set
\[
z_s:=\int_0^s e^{\gamma r}S(r)v\,\mathrm dr.
\]
By the spectral representation of the semigroup and the definition of $q_s(\lambda)$, we have
\[
(z_s,\varphi_n)_{L^2(\Omega)}=q_s(\lambda_n)v_n.
\]
Therefore, using \eqref{eq:qbounds}, we obtain
\begin{equation}\label{eq:Qbounds}
\begin{aligned}
\sum_{n=1}^{\infty}\lambda_n^2
|(z_s,\varphi_n)_{L^2(\Omega)}|^2
&=\sum_{n=1}^{\infty}\lambda_n^2q_s(\lambda_n)^2|v_n|^2\\
&\leq C_s^2\sum_{n=1}^{\infty}|v_n|^2\\
&=C_s^2\|v\|_{L^2(\Omega)}^2.
\end{aligned}
\end{equation}
By the spectral characterization of $D(A)$, this estimate shows that $z_s\in D(A)$ and
\[
\|Az_s\|_{L^2(\Omega)}\leq C_s\|v\|_{L^2(\Omega)}.
\]}

\subsection{\textcolor{black}{Local observation estimates}}

For $\Lambda>0$, define the spectral projection
\begin{equation}\label{eq:projection}
P_\Lambda v=\sum_{\lambda_n\leq\Lambda}v_n\varphi_n.
\end{equation}
Orthogonality gives
\begin{equation}\label{eq:projectioncontract}
\|P_\rho v\|_{L^2(\Omega)}
\leq\|P_Lv\|_{L^2(\Omega)}
\leq\|v\|_{L^2(\Omega)},
\qquad 0<\rho\leq L,
\end{equation}
since $\operatorname{Ran}P_\rho\subset\operatorname{Ran}P_L$.

\begin{lemma}[Local spectral inequality]\label{lem:spectral}
There is a constant $C_{\mathrm{sp}}\geq1$, depending only on $\Omega$ and $\Omega_0$, such that
\begin{equation}\label{eq:spectral}
\|z\|_{L^2(\Omega)}
\leq C_{\mathrm{sp}}e^{C_{\mathrm{sp}}\sqrt\Lambda}
\|z\|_{L^2(\Omega_0)},
\qquad z\in\operatorname{Ran}P_\Lambda,\quad\Lambda>0.
\end{equation}
\end{lemma}
\begin{proof}
Since $\Omega$ has a $C^2$ boundary, it is locally star-shaped. The local spectral inequality therefore follows from \cite[Theorem 3]{Apraiz2014}, applied with a ball $B_R(x_0)$ such that $B_R(x_0)\Subset\Omega_0$ and $B_{4R}(x_0)\Subset\Omega$.
\end{proof}

\begin{remark}[Spectral projections on the observation region]\label{rem:localprojection}
The contraction property in \eqref{eq:projectioncontract} holds in $L^2(\Omega)$. On the observation region, a general $v\in L^2(\Omega)$ satisfies
\begin{equation}\label{eq:localprojection}
\|P_\Lambda v\|_{L^2(\Omega_0)}
\leq\|v\|_{L^2(\Omega_0)}
+\|(I-P_\Lambda)v\|_{L^2(\Omega_0)}
\leq\|v\|_{L^2(\Omega_0)}
+\|(I-P_\Lambda)v\|_{L^2(\Omega)}.
\end{equation}
Consequently, applying \eqref{eq:spectral} to a spectral projection of a general $v\in L^2(\Omega)$ requires an estimate of the high-frequency remainder $(I-P_\Lambda)v$ in \eqref{eq:localprojection}.
\end{remark}

\section{\textcolor{black}{Nonuniqueness for a single local observation}}\label{sec:singlelocal}

\textcolor{black}{We now show that a single local observation does not, in general, determine the source, even under the a priori regularity considered above.}

Cheng and Liu \cite[Section 2, equations (2.2)--(2.3)]{ChengLiu2020} constructed a nonuniqueness example for a single local measurement in the one-dimensional setting. We extend this result to general bounded domains and further verify that the constructed sources satisfy the $D(A)$ a priori regularity required in our setting.

\begin{proposition}[Nonuniqueness for one local measurement]\label{prop:singlelocal}
\textcolor{black}{Assume that $\Omega\setminus\overline{\Omega_0}$ contains a nonempty open set. Fix $T_*\in(0,T]$ and $M_0>0$. Then there exist distinct sources $f_1,f_2\in\mathcal F_{M_0}$}
whose solutions with the same initial value satisfy
\begin{equation}\label{eq:singlelocalzero}
u[f_1](T_*)=u[f_2](T_*)
\quad\text{in }L^2(\Omega_0).
\end{equation}
\end{proposition}

{\color{black}\begin{proof}
Choose $0\ne\psi\in C_0^\infty(\Omega\setminus\overline{\Omega_0})$ small enough so that
\[
e^{\gamma T_*}\|A^2\psi\|_{L^2(\Omega)}\leq c_{T_*}M_0.
\]
Then $\psi\in D(A^2)$ and $\psi|_{\Omega_0}=0$. Write $\psi_n=(\psi,\varphi_n)_{L^2(\Omega)}$.

Set $f_2=0$ and
\[
f_1=\sum_{n=1}^{\infty}e^{\gamma T_*}\frac{\psi_n}{q_{T_*}(\lambda_n)}\varphi_n.
\]
By Lemma \ref{lem:multiplier}, $q_{T_*}(\lambda_n)\geq c_{T_*}/\lambda_n>0$. Hence
\[
\|Af_1\|_{L^2(\Omega)}^2
\leq \frac{e^{2\gamma T_*}}{c_{T_*}^2}\|A^2\psi\|_{L^2(\Omega)}^2
\leq M_0^2,
\]
so $f_1\in D(A)$. Since $\psi\ne0$, $f_1\ne0=f_2$. Thus $f_1,f_2\in\mathcal F_{M_0}$.

Let $w=u[f_1]-u[f_2]$. By \eqref{eq:wQ},
\[
w_n(T_*)=e^{-\gamma T_*}q_{T_*}(\lambda_n)(f_1-f_2,\varphi_n)_{L^2(\Omega)}=\psi_n.
\]
Hence $w(T_*)=\psi$. Since $\psi|_{\Omega_0}=0$, we get
\[
u[f_1](\cdot,T_*)|_{\Omega_0}=u[f_2](\cdot,T_*)|_{\Omega_0}.
\]
This proves the proposition.
\end{proof}}

\begin{remark}\label{rem:singlelocal}\color{black}
The construction in Proposition \ref{prop:singlelocal} uses two facts. First, \(\Omega\setminus\overline{\Omega_0}\) contains a nonempty open set, so \(w(T_*)\) can be supported outside \(\Omega_0\). Second, at a single time \(T_*\),
\[
w_n(T_*)=e^{-\gamma T_*}q_{T_*}(\lambda_n)(f_1-f_2,\varphi_n),
\qquad q_{T_*}(\lambda_n)\asymp\lambda_n^{-1}.
\]
The inverse multiplier gains only one power of \(\lambda_n\). Hence a nonzero
\(\psi\in C_0^\infty(\Omega\setminus\overline{\Omega_0})\subset D(A^2)\)
can be inverted into a source difference in \(D(A)\). This gives nonuniqueness even in \(\mathcal F_{M_0}\).

Other conditions can restore uniqueness, but with different requirements. In the one-dimensional setting considered by Cheng and Liu, a real-analytic source allows local vanishing to extend globally, so no a priori bound is needed \cite[Section 2]{ChengLiu2020}. In a different setting with a time-dependent source, Yu, Li, and Zhang \cite{YuLiZhang2026} obtained conditional logarithmic stability from terminal observations on a set of low Hausdorff dimension, under a spectral Sobolev prior and a quantitative noncancellation condition on the terminal spectral multipliers; their result also assumes that the prescribed temporal forcing vanishes on a nontrivial interval immediately preceding the observation time. For full-domain observation \(\Omega_0=\Omega\), uniqueness for \(L^2\) sources needs no \(D(A)\) bound; see \cite[Section 1]{ChengLiu2020} and \cite[Theorem 9.1.1]{Isakov2006}. For two local measurements, Cheng and Liu \cite{ChengLiu2020} proved uniqueness for \(L^2\) sources on an interval under a non-resonance condition, and discussed extensions to balls and cubes; their result does not cover general bounded domains. For the complex Ginzburg--Landau equation with diffusion coefficient \(a+ib\), where \(a>0\) and \(b\neq0\), Cheng et al. \cite{ChengLiZhangZhang2025} proved uniqueness from two local measurements under an analytic-boundary assumption, with complex-valued source and solution and initial data satisfying \(u_0\in H_0^1(\Omega)\cap H^2(\Omega)\).

In this paper, two observation times give qualitative uniqueness without a source regularity prior: combining the two observations cancels the \((0,T_1)\) part and leaves a positive-time heat evolution, producing \(e^{-aT_1\lambda_n}\) and excluding the single-time construction. The a priori class \(\mathcal F_{M_0}\) is not needed for this uniqueness. It is used for quantitative logarithmic stability, to control the high-frequency tail and the local observation remainder.
\end{remark}

\section{\textcolor{black}{Proofs of the main results}}\label{sec:local}

We prove Theorems \ref{thm:uniqueness} and \ref{thm:stability} by spectral truncation. Throughout this section, we write the Fourier coefficients of the source difference explicitly as $\textcolor{black}{(f_1-f_2,\varphi_n)_{L^2(\Omega)}}$. In this section, $C$ denotes a positive constant depending only on $\Om$, $\om$, $a$, $\gamma$, $T_1$, and $T_2$.

\subsection{An identity for the two observations}

 It follows from \eqref{eq:wQ} that
\begin{equation}\label{eq:weightedstate}
\textcolor{black}{e^{\gamma t}w(t)=\int_0^t e^{-(aA-\gamma\Id)r}\textcolor{black}{(f_1-f_2)}\,\mathrm dr.}
\end{equation}
Set $\tau=T_2-T_1$. Introduce the auxiliary function
\begin{equation}\label{eq:Vdef}
 V=e^{\gamma\tau}w(T_2)-w(T_1).
\end{equation}
\textcolor{black}{This weighted difference is chosen to cancel the common contribution from the time interval $(0,T_1)$ in the two observations. It therefore isolates the source contribution over an interval of length $\tau$, propagated by the heat semigroup. The resulting identity below is the weighted two-time identity mentioned in the abstract. Its Fourier coefficients relate the observed quantity $V$ directly to those of $f_1-f_2$, and this relation is the starting point for both the uniqueness and stability arguments.}
Changing variables $r=T_1+s$ gives the integral identity
\begin{align}
 V
 &=e^{-\gamma T_1}\left(\int_0^{T_2}e^{-(aA-\gamma\Id)r}\textcolor{black}{(f_1-f_2)}\dd r
              -\int_0^{T_1}e^{-(aA-\gamma\Id)r}\textcolor{black}{(f_1-f_2)}\dd r\right)\notag\\
 &=e^{-\gamma T_1}\int_{T_1}^{T_2}
                  e^{-(aA-\gamma\Id)r}\textcolor{black}{(f_1-f_2)}\dd r\notag\\
 &=e^{-aT_1A} \int_0^\tau e^{-(aA-\gamma\Id)s}\textcolor{black}{(f_1-f_2)}\dd s\notag\\
&\textcolor{black}{=S(T_1)\int_0^\tau e^{-(aA-\gamma\Id)s}\textcolor{black}{(f_1-f_2)}\,\mathrm ds.}
 \label{eq:Videntity}
\end{align}
The integrands are continuous in $L^2(\Omega)$, and bounded linear operators commute with the Bochner integral. Thus \eqref{eq:Videntity} holds for every $\textcolor{black}{f_1-f_2}\in L^2(\Omega)$. \textcolor{black}{Taking the $L^2(\Omega)$-inner product with $\varphi_n$ gives}
\begin{equation}\label{eq:Vcoeff}
 V_n=e^{-aT_1\lambda_n}q_\tau(\lambda_n)\textcolor{black}{(f_1-f_2,\varphi_n)_{L^2(\Omega)}},
 \qquad
 \textcolor{black}{(f_1-f_2,\varphi_n)_{L^2(\Omega)}}=\frac{e^{aT_1\lambda_n}}{q_\tau(\lambda_n)}V_n.
\end{equation}
Since $\gamma>0$ and $\tau=T_2-T_1>0$, we have $e^{\gamma\tau}\geq1$. By the definition of $V$ and the triangle inequality, we obtain
\begin{equation}\label{eq:Vlocal}
 \begin{aligned}
 \norm{V}_{\HHloc}
 &\leq e^{\gamma\tau}\norm{w(T_2)}_{\HHloc}
            +\norm{w(T_1)}_{\HHloc}\\
 &\leq e^{\gamma\tau}\sum_{j=1}^{2}\norm{w(T_j)}_{\HHloc}.
 \end{aligned}
\end{equation}
\subsection{Estimates of the high-frequency components}

\textcolor{black}{We first estimate the spectral remainders. The final bound in Lemma \ref{lem:tails} requires only $f_1-f_2\in L^2(\Omega)$; it will be used in the uniqueness proof.}

\begin{lemma}[High-frequency remainder estimates]\label{lem:tails}
\textcolor{black}{Let $f_1,f_2\in\mathcal F_{M_0}$ and set $M=2M_0$. Then, for every $\rho,L>0$,}
\begin{equation}\label{eq:htail}
 \norm{(\Id-P_\rho)\textcolor{black}{(f_1-f_2)}}_{\HH}\leq\frac{M}{\rho},
\end{equation}
and
\begin{equation}\label{eq:Vtailprior}
 \norm{(\Id-P_L)V}_{\HH}
 \leq C_\tau M L^{-2}e^{-aT_1L}.
\end{equation}
For an arbitrary $\textcolor{black}{(f_1-f_2)}\in L^2(\Om)$,
\begin{equation}\label{eq:VtailL2}
 \norm{(\Id-P_L)V}_{\HH}
 \leq C_\tau L^{-1}e^{-aT_1L}\norm{\textcolor{black}{(f_1-f_2)}}_{\HH}.
\end{equation}
Here one may take $C_\tau=e^{\gamma\tau}/a$.
\end{lemma}
\begin{proof}
By Parseval's identity,
\begin{equation}\label{eq:htailproof}
\begin{aligned}
 \norm{(\Id-P_\rho)\textcolor{black}{(f_1-f_2)}}_{\HH}^2
 &=\sum_{\lambda_n>\rho}\abs{\textcolor{black}{(f_1-f_2,\varphi_n)_{L^2(\Omega)}}}^2\\
 &\leq\rho^{-2}\sum_{\lambda_n>\rho}\lambda_n^2
   \abs{\textcolor{black}{(f_1-f_2,\varphi_n)_{L^2(\Omega)}}}^2\\
 &\leq\rho^{-2}M^2.
\end{aligned}
\end{equation}
By \eqref{eq:Vcoeff} and the upper bound in \eqref{eq:qbounds}, we have

\begin{align}
 \norm{(\Id-P_L)V}_{\HH}^2
 &=\sum_{\lambda_n>L}e^{-2aT_1\lambda_n}
            q_\tau(\lambda_n)^2\abs{\textcolor{black}{(f_1-f_2,\varphi_n)_{L^2(\Omega)}}}^2\notag\\
 &\leq C_\tau^2\sum_{\lambda_n>L}
            e^{-2aT_1\lambda_n}\lambda_n^{-2}
            \abs{\textcolor{black}{(f_1-f_2,\varphi_n)_{L^2(\Omega)}}}^2\notag\\        
 &=\ C_\tau^2\sum_{\lambda_n>L}
            e^{-2aT_1\lambda_n}\lambda_n^{-4}
            \lambda_n^2\abs{\textcolor{black}{(f_1-f_2,\varphi_n)_{L^2(\Omega)}}}^2\notag\\
 &\leq C_\tau^2L^{-4}e^{-2aT_1L}M^2.
 \label{eq:Vtailproof}
\end{align}
For general $f_1-f_2\in L^2(\Om)$, using $\lambda_n^{-2}\leq L^{-2}$ in the second inequality above, we similarly obtain \eqref{eq:VtailL2}. Taking square roots completes the proof.
\end{proof}

\textcolor{black}{The three estimates above have distinct roles in the subsequent arguments. Estimate \eqref{eq:htail} controls the high-frequency part of the source difference and is used in the final step in the proof of Theorem \ref{thm:stability}. Estimate \eqref{eq:Vtailprior} controls the local observation remainder after applying the larger spectral cutoff, and is used in the initial spectral estimate in that proof. Estimate \eqref{eq:VtailL2}, which does not require the a priori source class, controls the spectral remainder of $V$ in the proof of uniqueness.}

\subsection{Proof of uniqueness}

\begin{proof}[Proof of Theorem \ref{thm:uniqueness}]
Assume \eqref{eq:equaldata}. Then $V=0$ in $L^2(\om)$. By Lemma \ref{lem:spectral} and \eqref{eq:localprojection}, we have
\begin{equation}\label{eq:uniqueprojection}
\begin{aligned}
\norm{P_LV}_{\HH}
&\leq C_{\mathrm{sp}}e^{C_{\mathrm{sp}}\sqrt L}
\norm{P_LV}_{\HHloc}\\
&=C_{\mathrm{sp}}e^{C_{\mathrm{sp}}\sqrt L}
\norm{V-(\Id-P_L)V}_{\HHloc}\\
&=C_{\mathrm{sp}}e^{C_{\mathrm{sp}}\sqrt L}
\norm{(\Id-P_L)V}_{\HHloc}\\
&\leq C_{\mathrm{sp}}e^{C_{\mathrm{sp}}\sqrt L}
\norm{(\Id-P_L)V}_{\HH}\\
&\leq C_{\mathrm{sp}}C_\tau L^{-1}
e^{-aT_1L+C_{\mathrm{sp}}\sqrt L}
\norm{\textcolor{black}{f_1-f_2}}_{\HH},
\end{aligned}
\end{equation}
where we have used $V=0$ in $L^2(\om)$, the identity
$P_LV=V-(\Id-P_L)V$, and \eqref{eq:VtailL2}.

On the other hand, by the triangle inequality and \eqref{eq:VtailL2},
\begin{align}
\norm{V}_{\HH}
&\leq\norm{P_LV}_{\HH}
+\norm{(\Id-P_L)V}_{\HH}\notag\\
&\leq C_{\mathrm{sp}}e^{C_{\mathrm{sp}}\sqrt L}
\norm{(\Id-P_L)V}_{\HH}
+\norm{(\Id-P_L)V}_{\HH}\notag\\
&=\left(1+C_{\mathrm{sp}}e^{C_{\mathrm{sp}}\sqrt L}\right)
\norm{(\Id-P_L)V}_{\HH}\notag\\
&\leq C_\tau L^{-1}e^{-aT_1L}
\left(1+C_{\mathrm{sp}}e^{C_{\mathrm{sp}}\sqrt L}\right)
\norm{\textcolor{black}{f_1-f_2}}_{\HH}.
\label{eq:uniquelimit}
\end{align}
Since $a>0$ and $T_1>0$, we have
\[
-aT_1L+C_{\mathrm{sp}}\sqrt L
=L\left(-aT_1+\frac{C_{\mathrm{sp}}}{\sqrt L}\right)
\longrightarrow-\infty
\qquad(L\to\infty).
\]
Consequently,
\[
L^{-1}e^{-aT_1L}
\left(1+C_{\mathrm{sp}}e^{C_{\mathrm{sp}}\sqrt L}\right)
\longrightarrow0
\qquad(L\to\infty).
\]
Since $C_\tau$ and $\norm{\textcolor{black}{f_1-f_2}}_{\HH}$ are independent of $L$, letting $L\to\infty$ in \eqref{eq:uniquelimit} gives $V=0$ in $L^2(\Om)$. By \eqref{eq:Vcoeff} and the positivity of $q_\tau(\lambda_n)$, we obtain $\textcolor{black}{(f_1-f_2,\varphi_n)_{L^2(\Omega)}}=0$ for every $n$. Hence $\textcolor{black}{f_1-f_2}=0$ in $L^2(\Om)$, that is, $f_1=f_2$. Finally, Lemma \ref{lem:state} gives $u[f_1]=u[f_2]$ in $\CT$.
\end{proof}

\begingroup
\color{black}
\subsection{Proof of conditional logarithmic stability}

We first establish a spectral estimate for the source difference. This estimate is the first result of this subsection and will be used directly in the proof of the conditional stability theorem.

\begin{lemma}[Spectral truncation estimate]\label{lem:master}
Let $f_1,f_2\in\mathcal F_{M_0}$ and set $M=2M_0$. For every
$\rho\geq\max\{1,\lambda_1\}$, the following estimate holds:
\begingroup
\small
\begin{equation}
\|f_1-f_2\|_{L^2(\Omega)}
\leq C\rho e^{aT_1\rho+C_{\mathrm{sp}}\sqrt{2\rho}}
\sum_{j=1}^{2}\|w(\cdot,T_j)\|_{L^2(\Omega_0)}
+\frac{CM}{\rho}e^{-aT_1\rho+C_{\mathrm{sp}}\sqrt{2\rho}}
+\frac{M}{\rho}.
\label{eq:master}
\end{equation}
\endgroup
Here $C>0$ is independent of $M$, $f_1$, and $f_2$.
\end{lemma}

\begin{proof}
 Since \(f_1,f_2\in\mathcal F_{M_0}\), we have
\[
\|A(f_1-f_2)\|_{L^2(\Omega)}
\leq \|Af_1\|_{L^2(\Omega)}
+\|Af_2\|_{L^2(\Omega)}
\leq 2M_0=M.
\]

We divide the proof into several steps.

\medskip
\noindent
\textbf{Step 1. Estimate of the local observation of \(P_{2\rho}V\).}

By the definition of the spectral projection,
\[
P_{2\rho}V=V-(I-P_{2\rho})V.
\]
Therefore, applying the triangle inequality in \(L^2(\Omega_0)\), we obtain
\[
\begin{aligned}
\|P_{2\rho}V\|_{L^2(\Omega_0)}
&\leq \|V\|_{L^2(\Omega_0)}
+\|(I-P_{2\rho})V\|_{L^2(\Omega_0)}\\
&\leq \|V\|_{L^2(\Omega_0)}
+\|(I-P_{2\rho})V\|_{L^2(\Omega)}.
\end{aligned}
\]
Here, the second inequality follows from
\(\Omega_0\subset\Omega\).

Using \eqref{eq:Vlocal}, we have
\[
\|V\|_{L^2(\Omega_0)}
\leq C_\tau
\sum_{j=1}^{2}
\|w(\cdot,T_j)\|_{L^2(\Omega_0)}.
\]
Moreover, applying \eqref{eq:Vtailprior} with \(L=2\rho\), we obtain
\[
\|(I-P_{2\rho})V\|_{L^2(\Omega)}
\leq \frac{CM}{(2\rho)^2}e^{-2aT_1\rho}.
\]
Combining the above estimates gives
\begin{equation}
\|P_{2\rho}V\|_{L^2(\Omega_0)}
\leq C\sum_{j=1}^{2}
\|w(\cdot,T_j)\|_{L^2(\Omega_0)}
+\frac{CM}{\rho^2}e^{-2aT_1\rho}.
\label{eq:largecutofflocal}
\end{equation}

\medskip
\noindent
\textbf{Step 2. Global estimate of \(P_{2\rho}V\).}

Since \(P_{2\rho}V\in\operatorname{Ran}P_{2\rho}\), the spectral inequality gives
\[
\|P_{2\rho}V\|_{L^2(\Omega)}
\leq C_{\mathrm{sp}}e^{C_{\mathrm{sp}}\sqrt{2\rho}}
\|P_{2\rho}V\|_{L^2(\Omega_0)}.
\]
Substituting \eqref{eq:largecutofflocal} into this inequality, we obtain
\begin{equation}
\begin{aligned}
\|P_{2\rho}V\|_{L^2(\Omega)}
\leq{}&
C e^{C_{\mathrm{sp}}\sqrt{2\rho}}
\sum_{j=1}^{2}
\|w(\cdot,T_j)\|_{L^2(\Omega_0)}\\
&+\frac{CM}{\rho^2}
e^{-2aT_1\rho+C_{\mathrm{sp}}\sqrt{2\rho}}.
\end{aligned}
\label{eq:largecutoffglobal}
\end{equation}

\medskip
\noindent
\textbf{Step 3. Comparison of the two spectral projections.}

Since \(\operatorname{Ran}P_\rho\subset
\operatorname{Ran}P_{2\rho}\), we have
\[
\begin{aligned}
\|P_{2\rho}V\|_{L^2(\Omega)}^2
&=\sum_{\lambda_n\leq 2\rho}|V_n|^2\\
&=\sum_{\lambda_n\leq\rho}|V_n|^2
+\sum_{\rho<\lambda_n\leq2\rho}|V_n|^2\\
&\geq \sum_{\lambda_n\leq\rho}|V_n|^2\\
&=\|P_\rho V\|_{L^2(\Omega)}^2.
\end{aligned}
\]
Consequently,
\begin{equation}
\|P_\rho V\|_{L^2(\Omega)}
\leq \|P_{2\rho}V\|_{L^2(\Omega)}.
\label{eq:smallerV}
\end{equation}

\medskip
\noindent
\textbf{Step 4. Estimate of the low-frequency part of the source difference.}

Recall that
\[
V_n=e^{-aT_1\lambda_n}q_\tau(\lambda_n)
(f_1-f_2,\varphi_n)_{L^2(\Omega)}.
\]
Thus, for \(\lambda_n\leq\rho\),
\[
(f_1-f_2,\varphi_n)_{L^2(\Omega)}
=\frac{e^{aT_1\lambda_n}}{q_\tau(\lambda_n)}V_n.
\]
By Lemma~2.2, there exists \(c_\tau>0\) such that
\[
q_\tau(\lambda_n)\geq\frac{c_\tau}{\lambda_n}.
\]
It follows that
\[
\begin{aligned}
|(f_1-f_2,\varphi_n)_{L^2(\Omega)}|
&\leq c_\tau^{-1}\lambda_n
e^{aT_1\lambda_n}|V_n|\\
&\leq c_\tau^{-1}\rho e^{aT_1\rho}|V_n|.
\end{aligned}
\]
The last inequality follows from
\(\lambda_n\leq\rho\) and \(aT_1>0\).
Squaring both sides and summing over all indices satisfying
\(\lambda_n\leq\rho\), we obtain
\begin{equation}
\begin{aligned}
\|P_\rho(f_1-f_2)\|_{L^2(\Omega)}^2
&=\sum_{\lambda_n\leq\rho}
|(f_1-f_2,\varphi_n)_{L^2(\Omega)}|^2\\
&\leq C\rho^2e^{2aT_1\rho}
\sum_{\lambda_n\leq\rho}|V_n|^2.
\end{aligned}
\label{eq:lowinversecoeff}
\end{equation}
Taking square roots and using Parseval's identity, we get
\begin{equation}
\|P_\rho(f_1-f_2)\|_{L^2(\Omega)}
\leq C\rho e^{aT_1\rho}
\|P_\rho V\|_{L^2(\Omega)}.
\label{eq:lowinverse}
\end{equation}
Combining \eqref{eq:lowinverse} with \eqref{eq:smallerV}, we further obtain
\[
\|P_\rho(f_1-f_2)\|_{L^2(\Omega)}
\leq C\rho e^{aT_1\rho}
\|P_{2\rho}V\|_{L^2(\Omega)}.
\]
Substituting \eqref{eq:largecutoffglobal} into this estimate yields
\begin{equation}
\begin{aligned}
\|P_\rho(f_1-f_2)\|_{L^2(\Omega)}
\leq{}&
C\rho e^{aT_1\rho+C_{\mathrm{sp}}\sqrt{2\rho}}
\sum_{j=1}^{2}
\|w(\cdot,T_j)\|_{L^2(\Omega_0)}\\
&+\frac{CM}{\rho}
e^{-aT_1\rho+C_{\mathrm{sp}}\sqrt{2\rho}}.
\end{aligned}
\label{eq:lowdifference}
\end{equation}

\medskip
\noindent
\textbf{Step 5. Estimate of the high-frequency part of the source difference.}

By Parseval's identity and the definition of \(A\), we have
\[
\begin{aligned}
\|(I-P_\rho)(f_1-f_2)\|_{L^2(\Omega)}^2
&=\sum_{\lambda_n>\rho}
|(f_1-f_2,\varphi_n)_{L^2(\Omega)}|^2\\
&\leq \frac{1}{\rho^2}
\sum_{\lambda_n>\rho}
\lambda_n^2
|(f_1-f_2,\varphi_n)_{L^2(\Omega)}|^2\\
&\leq \frac{1}{\rho^2}
\|A(f_1-f_2)\|_{L^2(\Omega)}^2\\
&\leq \frac{M^2}{\rho^2}.
\end{aligned}
\]
Here, the second inequality follows from
\(\lambda_n>\rho\), and the last inequality follows from
\(\|A(f_1-f_2)\|_{L^2(\Omega)}\leq M\).
Taking square roots gives
\[
\|(I-P_\rho)(f_1-f_2)\|_{L^2(\Omega)}
\leq \frac{M}{\rho}.
\]

Finally, using the decomposition
\[
f_1-f_2=P_\rho(f_1-f_2)+(I-P_\rho)(f_1-f_2)
\]
and applying the triangle inequality, we obtain
\[
\begin{aligned}
\|f_1-f_2\|_{L^2(\Omega)}
\leq{}&
\|P_\rho(f_1-f_2)\|_{L^2(\Omega)}\\
&+\|(I-P_\rho)(f_1-f_2)\|_{L^2(\Omega)}.
\end{aligned}
\]
Substituting \eqref{eq:lowdifference} and \eqref{eq:htail}
into the above inequality, we arrive at
\[
\|f_1-f_2\|_{L^2(\Omega)}
\leq C\rho e^{aT_1\rho+C_{\mathrm{sp}}\sqrt{2\rho}}
\sum_{j=1}^{2}\|w(\cdot,T_j)\|_{L^2(\Omega_0)}
+\frac{CM}{\rho}e^{-aT_1\rho+C_{\mathrm{sp}}\sqrt{2\rho}}
+\frac{M}{\rho}.
\]
This completes the proof.
\end{proof}

\medskip
\noindent\textit{Proof of conditional logarithmic stability.}

To obtain the desired conditional stability estimates, we choose $\rho$ so as to balance the observation error term and the two terms controlled by the a priori bound in \eqref{eq:master}.

\begin{proof}[Proof of Theorem \ref{thm:stability}]
Since $f_1,f_2\in\mathcal F_{M_0}$, it is sufficient to prove Theorem \ref{thm:stability} under the condition
\[
\sum_{j=1}^{2}\|w(\cdot,T_j)\|_{L^2(\Omega_0)}\leq\eta_0 M
\]
for a sufficiently small constant $\eta_0>0$.

Set
\begin{equation}\label{eq:thresholds}
 \rho_*:=\max\left\{1,\lambda_1,
       \frac{8C_{\mathrm{sp}}^2}{a^2T_1^2}\right\},
 \qquad X_*:=\max\{1,2aT_1\rho_*\},
 \qquad \eta_0:=e^{-X_*}.
\end{equation}
Let
\[
\varepsilon=\sum_{j=1}^{2}\|w(\cdot,T_j)\|_{L^2(\Omega_0)}.
\]
If $\varepsilon=0$, the conclusion follows from Theorem \ref{thm:uniqueness}. We therefore assume $\varepsilon>0$. Under the smallness condition $\varepsilon/M\leq\eta_0$, define
\begin{equation}\label{eq:cutoffchoice}
 X=\textcolor{black}{\ln}\left(\frac{M}{\varepsilon}\right),
 \qquad
 \rho=\frac{X}{2aT_1}.
\end{equation}
Then $X\geq X_*$ and $\rho\geq\rho_*$. In particular,
\begin{equation}\label{eq:sqrtabsorb}
 C_{\mathrm{sp}}\sqrt{2\rho}\leq\frac{aT_1\rho}{2},
 \qquad aT_1\rho=\frac{X}{2}.
\end{equation}
By the definition of $X$, we also have $\varepsilon=Me^{-X}$.

\medskip
\noindent\textbf{Estimate for the source difference.}
Applying Lemma \ref{lem:master}, let $I_1$, $I_2$, and $I_3$ denote the three terms on the right-hand side of \eqref{eq:master}. Using $\varepsilon=Me^{-X}$ and \eqref{eq:sqrtabsorb}, we obtain
\textcolor{black}{\begin{align}
 I_1&\leq C\rho e^{3aT_1\rho/2}Me^{-X}
 =C\frac{X}{2aT_1}M e^{-X/4}
 \leq CMX e^{-X/4},\label{eq:I1}\\
 I_2&\leq\frac{CM}{\rho}e^{-aT_1\rho/2}
 =\frac{2aT_1CM}{X}e^{-X/4}
 \leq\frac{CM}{X}e^{-X/4},\label{eq:I2}\\
 I_3&=\frac{M}{\rho}=\frac{2aT_1M}{X}.\label{eq:I3}
\end{align}}
To bound the first two terms, we use the elementary estimate
\begin{equation}\label{eq:elementarymax}
 \sup_{X>0}X^2e^{-X/4}=64e^{-2}.
\end{equation}
Applying this bound to $I_1$, and using $e^{-X/4}\leq 1$ for $I_2$, we obtain
\[
\textcolor{black}{\begin{aligned}
 I_1&\leq CMX e^{-X/4}
 =\frac{CM}{X}\bigl(X^2e^{-X/4}\bigr)
 \leq\frac{CM}{X},\\
 I_2&\leq\frac{CM}{X}e^{-X/4}
 \leq\frac{CM}{X},
\end{aligned}}
\].
Together with $I_3=2aT_1M/X$, these estimates and \eqref{eq:master} give
\begin{equation}\label{eq:smalllog}
 \|f_1-f_2\|_{L^2(\Omega)}\leq\frac{CM}{X}
 =\frac{CM}{\displaystyle\textcolor{black}{\ln}\left(
 \frac{M}{\sum_{j=1}^{2}\|w(\cdot,T_j)\|_{L^2(\Omega_0)}}\right)}.
\end{equation}
This proves \eqref{eq:mainbound}.

\medskip
\noindent\textbf{Estimate for the solution difference.}
\textcolor{black}{The estimate for the solution difference differs from that for the source difference because the source-to-state multiplier $e^{-\gamma t}q_t(\lambda_n)$ is of order $\lambda_n^{-1}$ at high frequencies. In the low-frequency estimate, this factor offsets the $\lambda_n$-growth in the source-to-observation relation, so the prefactor $\rho$ in the source estimate is absent. In the high-frequency estimate, it provides one additional inverse power of $\lambda_n$, yielding a tail of order $\rho^{-2}$ rather than $\rho^{-1}$. This difference in spectral order leads to the squared-logarithmic denominator.}
For every $t\geq0$ and $\lambda>0$, we have
\[
e^{-\gamma t}q_t(\lambda)
=\int_0^t e^{-a\lambda(t-s)}e^{-\gamma s}\,\mathrm ds
\leq\frac{1}{a\lambda}.
\]
Together with $q_\tau(\lambda)\geq c_\tau/\lambda$, this yields
\[
\frac{e^{-\gamma t}q_t(\lambda)}{q_\tau(\lambda)}
\leq\frac{1}{ac_\tau},
\]
where the bound is independent of $t$. Thus, for each $\lambda_n\leq\rho$, equations \eqref{eq:wQ} and \eqref{eq:Vcoeff} give
\begin{equation}\label{eq:lowwcoeff}
\begin{aligned}
|(w(t),\varphi_n)_{L^2(\Omega)}|
&=e^{-\gamma t}q_t(\lambda_n)
  |(f_1-f_2,\varphi_n)_{L^2(\Omega)}|\\
&=e^{-\gamma t}q_t(\lambda_n)
  \frac{e^{aT_1\lambda_n}}{q_\tau(\lambda_n)}|V_n|\\
&\leq C e^{aT_1\lambda_n}|V_n|\\
&\leq C e^{aT_1\rho}|V_n|.
\end{aligned}
\end{equation}
Taking the square sum over all indices satisfying $\lambda_n\leq\rho$, we obtain
\[
\textcolor{black}{\begin{aligned}
\|P_\rho w(t)\|_{L^2(\Omega)}
&=\left(\sum_{\lambda_n\leq\rho}
 |(w(t),\varphi_n)_{L^2(\Omega)}|^2\right)^{1/2}\\
&\leq C e^{aT_1\rho}
 \left(\sum_{\lambda_n\leq\rho}|V_n|^2\right)^{1/2}\\
&=C e^{aT_1\rho}\|P_\rho V\|_{L^2(\Omega)}\\
&\leq C e^{aT_1\rho}\|P_{2\rho}V\|_{L^2(\Omega)}\\
&\leq C e^{aT_1\rho+C_{\mathrm{sp}}\sqrt{2\rho}}
 \left(e^{\gamma\tau}\varepsilon
       +\frac{C_\tau M}{4\rho^2}e^{-2aT_1\rho}\right)\\
&=C e^{\gamma\tau}\varepsilon
     e^{aT_1\rho+C_{\mathrm{sp}}\sqrt{2\rho}}
 +\frac{CC_\tau M}{4\rho^2}
     e^{-aT_1\rho+C_{\mathrm{sp}}\sqrt{2\rho}}\\
&\leq C\varepsilon e^{aT_1\rho+C_{\mathrm{sp}}\sqrt{2\rho}}
 +\frac{CM}{\rho^2}
   e^{-aT_1\rho+C_{\mathrm{sp}}\sqrt{2\rho}}.
\end{aligned}}
\]
Here the fourth line follows from the definition of the orthogonal spectral projections, and the fifth line follows from \eqref{eq:largecutoffglobal} together with
$\varepsilon=\sum_{j=1}^{2}\|w(\cdot,T_j)\|_{L^2(\Omega_0)}$; the last line absorbs the fixed factors $e^{\gamma\tau}$ and $C_\tau/4$ into $C$.
\textcolor{black}{For $\lambda_n>\rho$, using
\[
e^{-\gamma t}q_t(\lambda_n)
=\int_0^t e^{-a\lambda_n(t-s)}e^{-\gamma s}\,\mathrm ds
\leq\frac{1}{a\lambda_n},
\]
and the same a priori bound \eqref{eq:differenceprior} already imposed in Theorem \ref{thm:stability}, we obtain}
\[
\textcolor{black}{\begin{aligned}
\|(I-P_\rho)w(t)\|_{L^2(\Omega)}^2
&=\sum_{\lambda_n>\rho}
 |(w(t),\varphi_n)_{L^2(\Omega)}|^2\\
&=\sum_{\lambda_n>\rho}
 e^{-2\gamma t}q_t(\lambda_n)^2
 |(f_1-f_2,\varphi_n)_{L^2(\Omega)}|^2\\
&\leq\frac{1}{a^2}\sum_{\lambda_n>\rho}\lambda_n^{-2}
 |(f_1-f_2,\varphi_n)_{L^2(\Omega)}|^2\\
&\leq\frac{1}{a^2\rho^4}\sum_{\lambda_n>\rho}\lambda_n^2
 |(f_1-f_2,\varphi_n)_{L^2(\Omega)}|^2\\
&\leq\frac{1}{a^2\rho^4}
 \sum_{n=1}^{\infty}\lambda_n^2
 |(f_1-f_2,\varphi_n)_{L^2(\Omega)}|^2\\
&=\frac{1}{a^2\rho^4}
 \|A(f_1-f_2)\|_{L^2(\Omega)}^2\\
&\leq\frac{M^2}{a^2\rho^4}.
\end{aligned}}
\]
Taking square roots in the preceding estimate gives
\[
\begin{aligned}
\|(I-P_\rho)w(t)\|_{L^2(\Omega)}
&\leq\left(\frac{M^2}{a^2\rho^4}\right)^{1/2}
=\frac{M}{a\rho^2}.
\end{aligned}
\]
This bound is uniform for $t\in[0,T]$.
Combining the low- and high-frequency estimates, and using
$\varepsilon=Me^{-X}$,
$aT_1\rho=X/2$,
$C_{\mathrm{sp}}\sqrt{2\rho}\leq X/4$, and
$\rho=X/(2aT_1)$, we obtain
\begin{align*}
\|w\|_{C([0,T];L^2(\Omega))}
&\leq CMe^{-X/4}
 +\frac{CM}{\rho^2}e^{-X/4}
 +\frac{CM}{\rho^2}\\
&=\frac{CM}{X^2}\bigl(X^2e^{-X/4}\bigr)
 +\frac{CM(2aT_1)^2}{X^2}e^{-X/4}
 +\frac{CM(2aT_1)^2}{X^2}\\
&\leq\frac{CM}{X^2}\left(64e^{-2}+2(2aT_1)^2\right)\\
&\leq\frac{CM}{X^2},
\end{align*}
where we used $\rho=X/(2aT_1)$, $e^{-X/4}\leq1$, and
$\sup_{X>0}X^2e^{-X/4}=64e^{-2}$. In the last line, the fixed factor is absorbed into the constant $C$. This proves \eqref{eq:mainstate}. The estimates are uniform in $t$, so the constant is independent of $T\geq T_2$. The zero-data case follows from Theorem \ref{thm:uniqueness}.
\end{proof}

\endgroup

{\color{black}
\begin{remark}[Choice of the truncation parameters]\label{rem:twocutoffs}
We use two different spectral cutoffs in the proof. If we use the same cutoff \(\rho\) in \eqref{eq:largecutofflocal} and \eqref{eq:lowinverse}, the remainder is bounded by
\[
C\rho e^{aT_1\rho+C_{\mathrm{sp}}\sqrt{\rho}}
\frac{M}{\rho^2}e^{-aT_1\rho}
=\frac{CM}{\rho}e^{C_{\mathrm{sp}}\sqrt{\rho}}.
\]
This does not tend to \(0\) as \(\rho\to\infty\).

In general, let the observation cutoff be \(L\geq\rho\) and the source cutoff be \(\rho\). Then the remainder is bounded by
\begin{equation}\label{eq:cutoffgap}
CM\frac{\rho}{L^2}
\exp\left(-aT_1(L-\rho)+C_{\mathrm{sp}}\sqrt{L}\right).
\end{equation}
When \(L>\rho\), the heat semigroup gives an extra decay \(e^{-aT_1(L-\rho)}\). Taking \(L=2\rho\) gives the second term in \eqref{eq:master}. The same holds for \(L=\kappa\rho\) with any fixed \(\kappa>1\), since the linear decay \(-aT_1(\kappa-1)\rho\) dominates the spectral-inequality term \(C_{\mathrm{sp}}\sqrt{\kappa\rho}\).
\end{remark}
}

{\color{black}
\section{Conclusion}\label{sec:conclusion}

We establish uniqueness and conditional logarithmic stability for the inverse heat source problem with local measurements at fixed times. A single local measurement at one fixed time does not determine the source uniquely when the unobserved part of the domain contains a nonempty open set, even under a Dirichlet Laplacian a priori bound on the source difference. Using two local measurements at distinct positive times, we prove uniqueness in \(L^2(\Omega)\) without a non-resonance condition. The proof utilizes a weighted two-time identity for the heat semigroup.

To further explore the stability issue, we impose a Dirichlet Laplacian a priori bound on the source difference and consider the fixed admissible class \(\mathcal F_{M_0}\). We derive a conditional logarithmic stability estimate in the global \(L^2(\Omega)\) norm. We also obtain a stability estimate for the solution difference with a squared logarithmic denominator. The proof employs the local spectral inequality and two spectral cutoffs, where the gap between the cutoffs gives an additional exponential decay that compensates for the spectral growth.
{\color{black}

As possible future work, we may carry out numerical studies based on physics-informed neural networks to verify the theoretical logarithmic rate.
}

}

\end{document}